\documentclass[11pt]{amsart}

\usepackage{amsmath}
\usepackage{fullpage}
\usepackage{xspace}
\usepackage[psamsfonts]{amssymb}
\usepackage[utf8]{inputenc}
\usepackage{graphicx,color}
\usepackage[curve]{xy} 
\usepackage{hyperref}
\usepackage{graphicx}

\usepackage{amsmath}%
\usepackage{amsthm}%
\usepackage{amscd}
\usepackage{amsfonts}%
\usepackage{amssymb}%
\usepackage{graphicx}

\usepackage{mathrsfs}

\usepackage{tikz}
\usetikzlibrary{matrix,arrows}

\usepackage{tikz-cd}

\newtheorem{theorem}{Theorem}[section]
\newtheorem{proposition}[theorem]{Proposition}
\newtheorem{lemma}[theorem]{Lemma}

\newtheorem{remark}[theorem]{Remark}

\newcommand{\Z}{\mathbb{Z}}
\newcommand{\Q}{\mathbb{Q}}

\newcommand{\Fcal}{\mathcal{F}}

\newcommand{\BS}{\mathrm{BS}}

\makeatletter
\@namedef{subjclassname@2020}{%
  \textup{2020} Mathematics Subject Classification}
\makeatother

  \DeclareFontFamily{U}{wncy}{}
    \DeclareFontShape{U}{wncy}{m}{n}{<->wncyr10}{}
    \DeclareSymbolFont{mcy}{U}{wncy}{m}{n}
    \DeclareMathSymbol{\Sha}{\mathord}{mcy}{"58}

\begin{document}

\title[]{Conic Group Laws Underlying Endomorphisms of the B\"uchi Surface $B_4$}

\author{Fabrice Jaillet}
\address{Universit\'e Lyon 1, INSA Lyon, CNRS, LIRIS, UMR 5205, Bourg-en-Bresse, France. 
\url{https://orcid.org/0000-0002-7330-8116}}
\email[F. Jaillet]{fabrice.jaillet@liris.cnrs.fr}

\author{Pablo S\'aez}
\address{San Pedro de la Paz. Chile}
\email[P. S\'aez]{pablosaezphd@gmail.com}

\author{Xavier Vidaux}
\address{Universidad de Concepci\'on, Facultad de Ciencias F\'isicas y Matem\'aticas, Departamento de Matem\'atica, Casilla 160 C. Chile. \url{https://orcid.org/0000-0001-7680-031X}}
\email[X. Vidaux]{xvidaux@udec.cl}

\author{Maxim Vsemirnov}
\address{St. Petersburg Department of Steklov Mathematical Institute of Russian Academy of Sciences, POMI RAN, Fontanka 27, St. Petersburg, 191023. Russia. \url{https://orcid.org/0000-0002-0115-4533}}
\email[M. Vsemirnov]{vsemir@pdmi.ras.ru}


\thanks{X.V. was supported by the Research Project VRID2025001477INV from Universidad de Concepci\'on.}
\date{\today}

\begin{abstract}
We give a geometric description of the integral points on the affine B\"uchi surface 
$$
B_4\colon x_1^2-2x_2^2+x_3^2=x_2^2-2x_3^2+x_4^2=2
$$ 
by realizing it as the quotient of a three dimensional variety by the multiplicative group. The quotient carries two pencils of conics. This allows us to explain geometrically the known existence on this surface of two endomorphisms and two recurrences. We also make the connection with Buell's characterization of length $4$ B\"uchi sequences of integers. 
\end{abstract}

\maketitle


\section{Introduction}

A B\"uchi sequence of length $M$ -- or a $\BS_M$ for short -- is a sequence of integers $(x_1,\ldots,x_M)$ such that
\begin{equation}\label{EqBuchi}
x_n^2-2x_{n+1}^2+x_{n+2}^2=2, \qquad n=1,\ldots,M-2.
\end{equation}
These equations define an affine surface $B_M$. A $\BS_M$ is called \emph{trivial} if there exists an integer $x$ such that for $n=1,\dots,M$, we have $x_n^2=(x+n)^2$. B\"uchi's problem asks for an $M$ such that every $\BS_M$ is trivial. To this day, no non-trivial $\BS_5$ is known to exist, but B\"uchi's problem is open -- see \cite{Vojta2000,Pasten2013} for evidence towards a positive answer. 
This note intends to improve our understanding of $\BS_4$.

The $\BS_3$ were characterized in unpublished papers by D. Hensley \cite{Hensley83a, Hensley83b}, where he also describes a polynomial parametrization of (some of the) $\BS_4$ -- see \cite{SaezVidaux2011} for another characterization of the $BS_3$. Building on this work, the third author found a recurrence to produce infinitely many polynomial parametrizations and various non trivial maps on $B_4$ -- see \cite{Vidaux2011}. 
This construction was generalized in \cite{SaezVidauxVsemirnov2024}, where two non-trivial endomorphisms of $B_4$ are also described, together with two second-order recurrences. Both the endomorphisms and the recurrences were found by algebra. The purpose of this note is to give a geometric explanation for their existence. 

In Section \ref{secW}, we introduce a variety $W$, isomorphic to $B_4$, whose integral points correspond to B\"uchi sequences of integers and B\"uchi sequences of halves of odd integers. In Section \ref{secV}, we realize $W$ as the quotient of a three dimensional variety $V$ by a multiplicative group action. In Section \ref{secBuell}, we clarify the connection between $V$ and Buell's characterization of $\BS_4$, see \cite{Buell1987,JailletVidaux2025}. Section \ref{secLaw} is dedicated to recover the endomorphisms and the recurrences on $B_4$ starting from $V$. Indeed, the variety $V$ carries two pencils of conics, each endowed with a group law. After choosing in a very specific way
the neutral elements, both duplication formulas go down to two maps on $B_4$ which happen to be the two endomorphisms from \cite{SaezVidauxVsemirnov2024}, and the recurrences on the conics correspond to the recurrences on $B_4$.

\section{A variety isomorphic to $B_4$}\label{secW}

For a tuple $\sigma=(x_1,\dots,x_4)$, we denote by $\mu_i(\sigma)$ the tuple obtained by changing the sign of its $i$-th coordinate, and put $\mu_{ij}=\mu_i\circ\mu_j$. We also denote by $\tau$ the reversal map
$\tau(x_1,x_2,x_3,x_4)=(x_4,x_3,x_2,x_1)$.

Let $W$ be the affine variety defined by 
\begin{equation}\label{EqW}
\begin{cases}
9w_1^2-9w_2^2-w_3^2+9w_4^2=72\\
w_1w_4=w_2w_3.  
\end{cases}
\end{equation}

Note that we have the following trivial automorphisms of $W$: $\mu_{ij}$ for any $i\ne j$, $\rho_{14}$ that exchanges $w_1$ and $w_4$, and $\rho_{23}$ that exchanges $w_2$ and $w_3/3$. 

Let us call a \emph{$W_1$-sequence} an integral point on $W$ whose coordinates are odd. Let us call a \emph{$W_2$-sequence} an integral point on $W$ whose coordinates $w_1$ and $w_4$ have different parity, and $w_2$ and $w_3$ have different parity. Note that $w_3$ is automatically a multiple of $3$ (for both $W_1$ and $W_2$ sequences).

\begin{remark}\label{corBW}
Each integer point of $W$ is either a $W_1$-sequence or a $W_2$-sequence. 
\end{remark}
\begin{proof}
It follows from \eqref{EqW} that
\begin{equation}\label{EqWmv}
     9(w_1+w_4)^2-(3w_2+w_3)^2-12w_2 w_3=72.                     
\end{equation}
Taking it modulo $2$ we obtain that $w_1$ and $w_4$ have the same parity if and only if $w_2$ and $w_3$ have the same parity.  Now the second relation in \eqref{EqW} implies that, for any integer point on $W$ which is not a  $W_2$ sequence, all coordinates $w_1$,\dots, $w_4$ have the same parity.  Thus, it remains to exclude the case when all of them are even.
But in that case the left-hand side of \eqref{EqWmv} modulo $16$ can take only values $0$, $\pm4$.
\end{proof}

\begin{lemma}\label{lemBW}
The map 
$$
\psi_W\colon (w_1,w_2,w_3,w_4)\mapsto \left(\frac{w_1-w_4}{2},\frac{w_3-3w_2}{6},\frac{w_3+3w_2}{6},\frac{w_1+w_4}{2}\right)
$$
with inverse
$$
(x_1,x_2,x_3,x_4)\mapsto (x_4+x_1,x_3-x_2,3(x_3+x_2),x_4-x_1)
$$
is an isomorphism between $B_4$ and $W$. Moreover, $W_1$-sequences correspond to B\"uchi sequences of integers, and $W_2$-sequences correspond to B\"uchi sequences of the form $(y_1/2,\dots,y_4/2)$ with each $y_i$ an odd integer. 
\end{lemma}
\begin{proof}
We leave to the reader verifying that the two maps are inverses of each other. If $(x_1,\dots,x_4)\in B_4$ and $(w_1,w_2,w_3,w_4)=(x_4+x_1,x_3-x_2,3(x_3+x_2),x_4-x_1)$, then
$$
0=(x_4^2-2x_3^2+x_2^2)-(x_3^2-2x_2^2+x_1^2)=x_4^2-3(x_3^2-x_2^2)-x_1^2
$$
hence
$$
w_1w_4=(x_4+x_1)(x_4-x_1)=3(x_3-x_2)(x_3+x_2)=w_2w_3
$$
and 
$$
\begin{aligned}
9w_1^2-9w_2^2-w_3^2+9w_4^2&=9(x_4+x_1)^2-9(x_3-x_2)^2-(3(x_3+x_2))^2+9(x_4-x_1)^2\\
&=18(x_4^2+x_1^2-x_3^2-x_2^2)\\
&= 18((x_4^2-2x_3^2+x_2^2)+(x_3^2-2x_2^2+x_1^2))=72.
\end{aligned}
$$
If moreover the $x_i$ are integers, then \eqref{EqBuchi} implies that the $x_i$ alternate parity, so each  $w_i$ is odd, so we get a $W_1$-sequence.  Assume that we have $x_i=y_i/2$ with $y_i$ odd for each $i$. We have $w_1=x_4+x_1=(y_4+y_1)/2\in\Z$ and $w_4=x_4-x_1=(y_4-y_1)/2\in\Z$, and it is easy to see that they have opposite parity. Similarly we have $w_2=x_3-x_2=(y_3-y_2)/2\in\Z$ and $w_3=3(x_3+x_2)=3(y_3+y_2)/2\in\Z$, and again it is easy to see that they have opposite parity. So $(w_1,\dots,w_4)$ is a $W_2$-sequence.

If $(w_1,\dots,w_4)\in W$ and $(x_1,x_2,x_3,x_4)=\left(\frac{w_1-w_4}{2},\frac{w_3-3w_2}{6},\frac{w_3+3w_2}{6},\frac{w_1+w_4}{2}\right)$, then
$$
\begin{aligned}
36(x_4^2-2x_3^2+x_2^2)&=9(w_1+w_4)^2-2(w_3+3w_2)^2+(w_3-3w_2)^2\\
&=9w_1^2-w_3^2-9w_2^2+9w_4^2+18w_1w_4-18w_2w_3=72
\end{aligned}
$$
and
$$
\begin{aligned}
36(x_3^2-2x_2^2+x_1^2)&=(w_3+3w_2)^2-2(w_3-3w_2)^2+9(w_1-w_4)^2\\
&=9w_1^2-w_3^2-9w_2^2+9w_4^2+18w_2w_3-18w_1w_4=72. 
\end{aligned}
$$
If moreover the $w_i$ form a $W_1$-sequence, then the image by $\psi_W$ is clearly a sequence of integers (recall that $w_3$ is a multiple of $3$). Similarly, if the $w_i$ form a $W_2$-sequence, then the image by $\psi_W$ is clearly a sequence with entries $y_i/2$ with $y_i$ odd integers. 
\end{proof}

\paragraph{Trivial automorphisms.} Recall that $\rho_{14}$ denotes the map that exchanges $w_1$ and $w_4$, and $\rho_{23}$ denotes the map that exchanges $w_2$ and $w_3/3$. The trivial automorphisms of $B_4$, $\tau$, $\mu_1$, \dots, $\mu_4$, are sent to trivial automorphisms of $W$ by conjugation: 
$$
\psi_W^{-1}\tau(\sigma)=(x_1+x_4,x_2-x_3,3(x_2+x_3),x_1-x_4)=\mu_{24}\psi_W^{-1}(\sigma),
$$
$$
\psi_W^{-1}\mu_1(\sigma)=(x_4-x_1,x_3-x_2,3(x_3+x_2),x_4+x_1)=\rho_{14}\psi_W^{-1}(\sigma),
$$
$$
\psi_W^{-1}\mu_2(\sigma)=(x_4+x_1,x_3+x_2,3(x_3-x_2),x_4-x_1)=\rho_{23}\psi_W^{-1}(\sigma),
$$
$$
\psi_W^{-1}\mu_3(\sigma)=(x_4+x_1,-x_3-x_2,3(-x_3+x_2),x_4-x_1)=\mu_{23}\rho_{23}\psi_W^{-1}(\sigma),
$$
$$
\psi_W^{-1}\mu_4(\sigma)=(-x_4+x_1,x_3-x_2,3(x_3+x_2),-x_4-x_1)=\mu_{14}\rho_{14}\psi_W^{-1}(\sigma).
$$
The group of trivial automorphisms of $B_4$ is isomorphic to the group of trivial automorphisms of $W$ and we can take $\mu_{24}$, $\mu_{23}$, $\mu_{14}$, $\rho_{14}$ and $\rho_{23}$ as the generators of the latter.

\paragraph{Trivial sequences.} Modulo trivial automorphisms of $W$, B\"uchi trivial sequences correspond to 
$$
\psi_W^{-1}(x,x+1,x+2,x+3)=(2x+3,1,3(2x+3),3).
$$

\section{Two pencils of conics }\label{secV}

Let $V$ be the affine variety defined by
\begin{equation}\label{EqV} 
(9v_2^2-v_1^2)v_3^2-(9v_2^2-9v_1^2)v_4^2-72=0. 
\end{equation}
Note that Equation \eqref{EqV} can be rewritten as
\begin{equation}\label{EqV2} 
(9v_4^2-v_3^2)v_1^2-(9v_4^2-9v_3^2)v_2^2-72=0, 
\end{equation}
so 
$$
\lambda\colon (v_1,v_2,v_3,v_4)\mapsto(v_3,v_4,v_1,v_2)
$$ 
is an automorphism of $V$, as well as 
$$
\eta\colon (v_1,v_2,v_3,v_4)\mapsto(v_4,v_3/3,3v_2,v_1).
$$
For any $\alpha\ne0$, we also have an automorphism 
$$
\nu_\alpha\colon (v_1,v_2,v_3,v_4)\mapsto(\alpha v_1,\alpha v_2,v_3/\alpha,v_4/\alpha). 
$$

\begin{lemma}\label{lemaction}
The Segre-like map 
$$
\psi_V\colon (v_1,v_2,v_3,v_4)\mapsto (v_1v_4,v_2v_4,v_1v_3,v_2v_3)
$$
is a surjective morphism from $V$ to $W$. Indeed, if $(w_1,\dots,w_4)\in W$, an antecedent by $\psi_V$ is
$$
\begin{cases}
(1,w_2/w_1,w_3,w_1)&\textrm{if $w_1\ne0$}\\
(0,1,w_4,w_2)&\textrm{if $w_1=0$ and $w_3=0$}\\
(w_3,w_4,1,0)&\textrm{if $w_1=0$ and $w_3\ne0$}.
\end{cases}
$$
Moreover, we have 
$\psi_V(v_1,\dots,v_4)=\psi_V(u_1,\dots,u_4)$ if and only if there exists $\alpha\ne0$ such that $(v_1,\dots,v_4)=\nu_\alpha(u_1,\dots,u_4)$. So $W$ is the quotient of $V$ by the action of the multiplicative group: 
$$
\begin{array}{ccc}
\mathbb{G}_{\rm m}\times V&\to&V\\
(\alpha,(v_1,\dots,v_4))&\mapsto& \nu_\alpha(v_1,\dots,v_4). 
\end{array}
$$ 
\end{lemma}
\begin{proof} 
Let $(v_1,\dots,v_4)\in V$ and $(w_1,\dots,w_4)=\psi_V(v_1,\dots,v_4)$. We clearly have $w_1w_4=w_2w_3$ and 
$$
9w_1^2-9w_2^2-w_3^2+9w_4^2=9v_1^2v_4^2-9v_2^2v_4^2-v_1^2v_3^2+9v_2^2v_3^2
=72, 
$$
so $(w_1,\dots,w_4)$ lies in $W$. We let the reader verify that $\psi_V$ is surjective (one only needs $w_1w_4=w_2w_3$ from the definition of $W$).

We now prove the equivalence. From right to left, we note that: 
$$
\psi_V(\nu_\alpha(v_1,\dots,v_4))=
\left((\alpha v_1)\frac{v_4}{\alpha},(\alpha v_2)\frac{v_4}{\alpha},(\alpha v_1)\frac{v_3}{\alpha},(\alpha v_2)\frac{v_3}{\alpha}\right)=\psi_V(v_1,\dots,v_4). 
$$
From left to right. If $\psi_V(v_1,\dots,v_4)=\psi_V(u_1,\dots,u_4)$, we have $v_1v_4=u_1u_4$, $v_2v_4=u_2u_4$, $v_1v_3=u_1u_3$ and $v_2v_3=u_2u_3$. If $u_4v_4\ne0$ we can choose $\alpha=\frac{u_4}{v_4}\ne0$, so $v_1=\alpha u_1$, $v_2=\alpha u_2$ and $v_4=\frac{u_4}{\alpha}$. It remains to show that $v_3=\frac{u_3}{\alpha}$. If $v_1\ne0$, then $u_1\ne0$ and $v_3=u_3\frac{u_1}{v_1}=\frac{u_3}{\alpha}$. If $v_1=0$, then $u_1=0$ as well, and Equation \eqref{EqV} reads $9v_2^2(v_3^2-v_4^2)=72$, so $v_2\ne0$, hence $u_2=v_2/\alpha\ne0$; we then use the relation $v_2v_3=u_2u_3$ to get $v_3=u_3\frac{u_2}{v_2}=\frac{u_3}{\alpha}$. In both cases $(v_1,\dots,v_4)=\nu_\alpha(u_1,\dots,u_4)$.

Assume $u_4v_4=0$. Without loss of generality, we may assume $v_4=0$. Since $0=v_1v_4=u_1u_4$ and $0=v_2v_4=u_2u_4$, we have either $u_4=0$, or $u_4\ne0$ with $u_1=u_2=0$, but the latter cannot happen by the analogue of Equation \eqref{EqV} for $u_i$'s. So we do have $u_4=0$. By Equation \eqref{EqV} we have $(9v_2^2-v_1^2)v_3^2=72$, so $v_3\ne0$, and for the same reason we have $u_3\ne0$. We choose $\alpha=\frac{u_3}{v_3}$, so we have $v_1=u_1\frac{u_3}{v_3}=\alpha u_1$, $v_2=u_2\frac{u_3}{v_3}=\alpha u_2$, $v_3=\frac{u_3}{\alpha}$ by definition of $\alpha$, and $v_4=0=\frac{u_4}{\alpha}$, so again $(v_1,\dots,v_4)=\nu_\alpha(u_1,\dots,u_4)$. 
\end{proof}

\begin{remark}
The action of $\mathbb{G}_m$ on $V$ is free. Indeed, if $\nu_\alpha(v)=v$ with $v\in V$, then $\alpha v_1=v_1$ and $\alpha v_2=v_2$, but either $v_1$ or $v_2$ is non-zero by Equation \eqref{EqV}. Therefore $\alpha=1$.
\end{remark}

We will say that two points on $V$ are \emph{equivalent} if they are in the same orbit, namely, if one is the image of the other one by some $\nu_\alpha$, or equivalently if they are sent by $\psi_V$ to the same point on $W$. We will denote by $\sim_V$ this equivalence relation. If $(v_1,\dots,v_4)\in V$, we will denote by $[v_1,\dots,v_4]$ its equivalence class. We denote by $\overline{\psi_V}$ the isomorphism $V/\mathbb{G}_{\rm m}\to W$ which sends $[v_1,\dots,v_4]$ to $\psi_V(v_1,\dots,v_4)$.

\paragraph{Trivial automorphisms.} The trivial automorphisms of $V/\mathbb{G}_{\rm m}$ are obtained from the automorphisms $\mu_{24}$, $\mu_{23}$, $\mu_{14}$, $\rho_{14}$ and $\rho_{23}$ of $W$ by conjugation. With $\beta=\overline\psi_V([v_1,\dots,v_4])=(v_1v_4,v_2v_4,v_1v_3,v_2v_3)$, we have 
$$
\mu_{24}(\beta)=(v_1v_4,-v_2v_4,v_1v_3,-v_2v_3)
=\overline\psi_V([v_1,-v_2,v_3,v_4])=\overline\psi_V\circ\mu_2[v_1,\dots,v_4],
$$
$$
\mu_{23}(\beta)=(v_1v_4,-v_2v_4,-v_1v_3,v_2v_3)
=\overline\psi_V([v_1,-v_2,-v_3,v_4])=\overline\psi_V\circ\mu_{23}[v_1,\dots,v_4],
$$
$$
\mu_{14}(\beta)=(-v_1v_4,v_2v_4,v_1v_3,-v_2v_3)
=\overline\psi_V([v_1,-v_2,v_3,-v_4])=\overline\psi_V\circ\mu_{24}[v_1,\dots,v_4],
$$
$$
\rho_{14}(\beta)=(v_2v_3,v_2v_4,v_1v_3,v_1v_4)=
\overline\psi_V([v_3,v_4,v_1,v_2])=\overline\psi_V\circ\lambda[v_1,\dots,v_4],
$$
$$
\rho_{23}(\beta)=(v_1v_4,(v_1v_3)/3,3v_2v_4,v_2v_3)=
\overline\psi_V([v_4,v_3/3,3v_2,v_1])=\overline\psi_V\circ\eta[v_1,v_2,v_3,v_4].
$$
So we can take $\mu_{2}$, $\mu_{23}$, $\mu_{24}$, $\lambda$ and $\eta$ as a set of generators for the group of trivial automorphisms of $V/\mathbb{G}_{\rm m}$. 

\paragraph{An integral representative.} Given a $W$-sequence $w=(w_1,\dots,w_4)$ with $w_1\ne0$, we may consider the following representative of its corresponding class $[v_1,\dots,v_4]$: 
$$
(f,k,h,g)=\left(\gcd(w_1,w_3),\frac{\gcd(w_1,w_3)w_2}{w_1},\frac{w_3}{\gcd(w_1,w_3)},\frac{w_1}{\gcd(w_1,w_3)}\right).
$$
Note that since $w_1w_4=w_2w_3$, we have that $w_1/\gcd(w_1,w_3)$ divides $w_2$, so all the four entries are integers. We call this antecedent $(f,k,h,g)$ the \emph{integral representative} of $w$ in $V$. 

This leads us to the following results: 

\begin{theorem} 
A sequence $\sigma=(x_1,x_2,x_3,x_4)$ is a B\"uchi sequence of integers if and only if there exists $(f,k,h,g)\in V(2\Z+1)$ (i.e. every entry is an odd integer) such that $\sigma=\psi_W\circ\psi_V(f,k,h,g)$, namely, 
$$
(x_1,x_2,x_3,x_4)=\left(\frac{fg-kh}{2}, \frac{fh-3kg}{6}, 
\frac{fh+3kg}{6},  \frac{fg+hk}{2}\right).
$$
Indeed, $x_4+x_1\ne0$ and we can take 
\begin{equation}\label{Eqabcd2fkhg}
	f=\gcd(x_4+x_1,3(x_2+x_3)),\quad
	k=\frac{(x_3-x_2)f}{x_4+x_1},\quad
	h=\frac{3(x_3+x_2)}{f},\quad
	g=\frac{x_4+x_1}{f},
	\end{equation}
so that $f>0$, and $h$ and $g$ are coprime, and $fh$ is a multiple of $3$. 
\end{theorem}
\begin{proof}

Given a B\"uchi sequence of integers $\sigma$, we consider the $W_1$-sequence 
$$
w=(w_1,\dots,w_4)=\psi_W^{-1}(\sigma)=(x_4+x_1,x_3-x_2,3(x_3+x_2),x_4-x_1),
$$
and then we can take $(f,k,h,g)$ to be the integral representative of $\overline\psi_V^{-1}(w)$ in $V$, as above (note that B\"uchi equations impose $x_4+x_1\ne0$). Clearly these four entries are odd integers (because $w$ is a $W_1$-sequence), $f$ is positive by definition, $h$ and $g$ are coprime by construction, and $fh=3(x_2+x_3)$ is trivially a multiple of $3$. 

Conversely, given $(f,k,h,g)\in V(2\Z+1)$, $\psi_V(f,k,h,g)=(fg,kg,fh,kh)$ is a point of $W$ whose coordinates are odd integers, so it is a $W_1$-sequence, so $\psi_W\circ\psi_V(f,k,h,g)$ is a B\"uchi sequence of integers. 
\end{proof}

\begin{theorem} 
A sequence $\sigma=(x_1,x_2,x_3,x_4)=(y_1/2,y_2/2,y_3/2,y_4/2)$ is a B\"uchi sequence with the $y_i$ being odd integers, if and only if there exists $(f,k,h,g)\in V(\Z)$, with exactly one of $f$, $k$, $h$ or $g$ even, such that $\sigma=\psi_W\circ\psi_V(f,k,h,g)$. Indeed, if $x_1+x_4\ne0$, we can take $(f,k,h,g)$ exactly as in \eqref{Eqabcd2fkhg} (the case $x_4+x_1=0$ corresponds to finitely many possible B\"uchi sequences, and an integral representative can easily be found with Lemma \ref{lemaction}). 
\end{theorem}
\begin{proof}
Given a B\"uchi sequence $\sigma=(y_1/2,y_2/2,y_3/2,y_4/2)$, we consider the $W_2$-sequence 
$$
w=(w_1,\dots,w_4)=\psi_W^{-1}(\sigma)=(x_4+x_1,x_3-x_2,3(x_3+x_2),x_4-x_1),
$$
and then we can take $(f,k,h,g)$ to be the integral representative of $\overline\psi_V^{-1}(w)$ in $V$, as above, as long as $x_4+x_1\ne0$, which we assume for the rest of the proof. Since $w$ is a $W_2$-sequence, we have four cases to consider. 

If $w_1$ and $w_3$ are even, then $w_2$ and $w_4$ are odd by definition of a $W_2$-sequence, and since $w_1w_4=w_2w_3$, $w_1$ and $w_3$ have the same order at $2$, hence also $f$ has the same order as $w_1$ and $w_3$. So $f$ is even, $k=\frac{fw_2}{w_1}$ is odd, $h=w_3/f$ is odd, and $g=w_1/f$ is odd. 

If $w_1$ is even and $w_3$ is odd, then $w_2$ is even, and $w_4$ is odd, and since $w_1w_4=w_2w_3$, $w_1$ and $w_2$ have the same order at $2$. So $f$ is odd, $k=\frac{fw_2}{w_1}$ is odd, $h=w_3/f$ is odd, and $g=w_1/f$ is even. 

If $w_1$ is odd and $w_3$ is even, then $w_2$ is odd. So $f$ is odd, $k=\frac{fw_2}{w_1}$ is odd, $h=w_3/f$ is even, and $g=w_1/f$ is odd. 

If $w_1$ is odd and $w_3$ is odd, then $w_2$ is even. So $f$ is odd, $k=\frac{fw_2}{w_1}$ is even, $h=w_3/f$ is odd, and $g=w_1/f$ is odd. 

Clearly $f$ is positive by definition, $h$ and $g$ are coprime by construction, and $fh=3(x_2+x_3)$ is trivially a multiple of $3$. 

Conversely, given $(f,k,h,g)\in V$, with one even entry, $\psi_V(f,k,h,g)=(fg,kg,fh,kh)$ is a point of $W$, and we see immediately that $w_1=fg$ cannot have the same parity as $w_4=kh$, and analogously for $w_2$ versus $w_3$. So it is a $W_2$-sequence, hence $\psi_W\circ\psi_V(f,k,h,g)$ is a B\"uchi sequence of the desired form. 
\end{proof}

\section{Connection with Buell's theorem}\label{secBuell}

Let $V_{\rm B}$ be the affine variety defined by the following equation in $(x,y,\ell,\kappa)$ -- see \cite{Buell1987} and \cite{JailletVidaux2025}: 
\begin{equation}\label{EqBuellQuad} 
9(\ell-\kappa)^2x^2+3(2\ell^2-6\kappa\ell+6\kappa^2)xy+(\ell-3\kappa)^2y^2-9=0. 
\end{equation}

\begin{proposition}
The map 
$$
\psi_B\colon (v_1,v_2,v_3,v_4)\mapsto \left(\frac{v_1-v_2}{2},\frac{-v_1+3v_2}{2},\frac{v_3+3v_4}{2},\frac{v_3+v_4}{2}\right)
$$
with inverse
$$
(x,y,\ell,\kappa)\mapsto (3x+y,x+y,-\ell+3\kappa,\ell-\kappa)
$$
is an isomorphism between $V$ and $V_{\rm B}$. 

Moreover, $(v_1,v_2,v_3,v_4)$ lies in $V(2\Z+1)$ and $v_3$ and $v_4$ are coprime, if and only if $(x,y,\ell,\kappa)$ lies in $V_{\rm B}(\Z)$ and $\kappa$ and $\ell$ are coprime and of opposite parity. 
\end{proposition}
\begin{proof}
One readily checks that $\psi_B$ is an isomorphism. 

If $v_1$, $v_2$, $v_3$ and $v_4$ are odd integers, then $(x,y,\ell,\kappa)=\psi_B(v_1,v_2,v_3,v_4)\in V_{\rm B}(\Z)$, and $\ell=\kappa+v_4$ implies that $\ell$ and $\kappa$ have opposite parity. Since also, $3\kappa-\ell=v_3$, any divisor in common between $\kappa$ and $\ell$ would divide both $v_3$ and $v_4$. 

If $(x,y,\ell,\kappa)$ is an integer point on $V_{\rm B}$, then $(v_1,v_2,v_3,v_4)=\psi_B^{-1}(x,y,\ell,\kappa)\in V(\Z)$. Clearly $v_3$ and $v_4$ are odd because $\ell$ and $\kappa$ have opposite parity. By equation \eqref{EqBuellQuad}, one sees that also $x$ and $y$ have opposite parity, so $v_1$ and $v_2$ are odd. Since $\kappa$ and $\ell$ are coprime, if $v_3$ and $v_4$ have a common divisor $d$, then $d$ divides $v_3+v_4=2\kappa$ and $d$ divides $3v_4+v_3=2\ell$, hence $d$ divides $2$, so $d=1$ because $v_3$ and $v_4$ are odd. Therefore, $v_3$ and $v_4$ are coprime. 
\end{proof}

\section{Recovering the endomorphisms and the recurrences}\label{secLaw}

We start with a well known lemma. 

\begin{lemma} \label{lemHyperGen} Let $\mathcal{H}$ be the curve defined by an equation of the form $aX^2-bY^2=c$, for some $a$, $b$ and $c$ in a field $\mathcal{F}$ of characteristic different from $2$, with $abc\ne0$.  
	Consider the addition law on $\mathcal{H}$ with neutral $N=(N_X,N_Y)$ (any point on the curve), given by $(X_3,Y_3)=(X_1,Y_1)\oplus(X_2,Y_2)$, where: 
	$$
	\begin{cases}
		X_3&=\frac{1}{c}( N_X(aX_1X_2+bY_1Y_2) - N_Y(bX_1Y_2+bX_2Y_1))\\
		Y_3&=\frac{1}{c}(N_X(aX_1Y_2+aX_2Y_1)- N_Y(aX_1X_2+bY_1Y_2)). 
	\end{cases}
	$$
	The opposite of $(X,Y)$ is given by: 
	$$
	\left(\frac{1}{c}(X(a N_X^2+bN_Y^2)-2b YN_X N_Y),
	-\frac{1}{c}(Y(aN_X^2+bN_Y^2) 
	-2aXN_XN_Y)\right)
	$$
	Let $R=(R_X,R_Y)$ be a point on $\mathcal{H}$ and, given an integer $n$, let $u_n=n\odot R$ denote the $n$-th multiple of $R$ with respect to $\oplus$. The sequence $(u_n)_{n\in\Z}$ satisfies the following second order recurrence relation: 
	$$
	u_{n+2}=\frac{2}{c}(aR_XN_X-bR_YN_Y)u_{n+1}-u_{n}, 
	$$
	where all the operations are in the $\mathcal{F}$-vector space $\mathcal{F}^2$. 
\end{lemma}
\begin{proof} This is standard. 
The second order recurrence comes immediately by adding the formulas given by $(X_{n+2},Y_{n+2})=(X_{n+1},Y_{n+1})\oplus R$ and $(X_{n},Y_{n})=(X_{n+1},Y_{n+1})\ominus R$.
\end{proof}

From now on, $\Fcal$ will denote any field of characteristic different from $2$ and $3$. 

Denote $\psi=\psi_W\circ\psi_V\colon V\longrightarrow B_4$, so we have: 
\begin{equation}\label{eqpsi}
\psi(f,k,h,g)=\left(\frac{fg-kh}{2}, \frac{fh-3kg}{6}, \frac{fh+3kg}{6},  \frac{fg+kh}{2}\right). 
\end{equation}

Given $Q=(F,K,H,G)\in V$, denote by $\psi^Q_{1}\colon\Fcal^2\to\Fcal^4$ the $\Fcal$-linear map $(h,g)\mapsto\psi(F,K,h,g)$, $\psi^Q_{-1}\colon\Fcal^2\to\Fcal^4$ the $\Fcal$-linear map $(f,k)\mapsto\psi(f,k,H,G)$, $V^Q_{1}$ the affine variety obtained from $V$ by specializing $v_1$ and $v_2$ to $F$ and $K$, and $V^Q_{-1}$ the affine variety obtained from $V$ by specializing $v_3$ and $v_4$ to $H$ and $G$, so that $V^Q_{1}$ and $V^Q_{-1}$ are defined by the equations: 
\begin{equation}\label{eqVFK}
(9F^2-9K^2)g^2-(F^2-9K^2)h^2-72=0
\end{equation}
and
\begin{equation}\label{eqVHG}
(9H^2-9G^2)k^2-(H^2-9G^2)f^2-72=0. 
\end{equation}
Write 
$P^Q_{1}(h,g)=(9F^2-9K^2)g^2-(F^2-9K^2)h^2-72$ and $P^Q_{-1}(f,k)=(9H^2-9G^2)k^2-(H^2-9G^2)f^2-72$. 
Note that $P^Q_{1}(H,G)=P^Q_{-1}(F,K)$ (formally, and is indeed $0$). Note also that $\psi^Q_{1}$ sends a point of $V^Q_{1}$ to $B_4$, and $\psi^Q_{-1}$ sends a point of $V^Q_{-1}$ to $B_4$. Also we will consider the special points $Q_1=(H,G)\in V^Q_{1}$ and $Q_{-1}=(F,K)\in V^Q_{-1}$.

\begin{lemma}\label{lemSpeV}
Let $Q=(F,K,H,G)\in V$. If $F\in\{\pm K,\pm 3K\}$ or $H\in\{\pm G,\pm 3G\}$, then $\psi(Q)$ is a trivial B\"uchi sequence. 
\end{lemma}
\begin{proof}
By symmetry, it is enough to consider the case of $V^Q_{1}$ and $F\in\{ \pm K, \pm 3K  \}$. 

If $F=\varepsilon K$, $\varepsilon\in\{\pm1\}$, then $V^Q_{1}$ is defined by $F^2h^2=9$, so $h=\pm\frac{3}{F}$, hence 
$$
\begin{aligned}
\psi^Q_{1}(h,g)&=\left(\frac{Fg\mp 3\varepsilon}{2}, \frac{\pm 3-3\varepsilon Fg}{6}, \frac{\pm 3+3\varepsilon Fg}{6},  \frac{Fg\pm 3\varepsilon}{2}\right)\\
&= \left(
   \pm\varepsilon \left (\frac{\pm\varepsilon Fg-3}{2}\right),
   \mp            \left (\frac{\pm\varepsilon Fg-1}{2}\right),
   \pm            \left (\frac{\pm\varepsilon Fg+1}{2}\right),
   \pm\varepsilon \left (\frac{\pm\varepsilon Fg+3}{2}\right)
   \right)
\end{aligned}
$$
so $(\varepsilon K, K,H,G)$ is sent to a trivial sequence. 

If $F=3\varepsilon K$, $\varepsilon\in\{\pm1\}$, then $V^Q_{1}$ is defined by $K^2g^2=1$, so $g=\pm\frac{1}{K}$, hence 
$$
\begin{aligned}
\psi^Q_{1}(h,g)&=\left(\frac{\pm3\varepsilon-Kh}{2}, \frac{3\varepsilon Kh\mp3}{6}, \frac{3\varepsilon Kh\pm3}{6},  \frac{\pm3\varepsilon+Kh}{2}\right)\\
&=\left(
   \mp\varepsilon \left (\frac{\pm\varepsilon Kh-3}{2}\right),
   \pm            \left (\frac{\pm\varepsilon Kh-1}{2}\right),
   \pm            \left (\frac{\pm\varepsilon Kh+1}{2}\right),
   \pm\varepsilon \left (\frac{\pm\varepsilon Kh+3}{2}\right)
   \right)
\end{aligned}
$$
so $(3\varepsilon K, K,H,G)$ is sent to a trivial sequence. 
\end{proof}

From now on, when dealing with $V^Q_{1}$, we will assume that we have $F\notin\{\pm K,\pm3K\}$, and when dealing with $V^Q_{-1}$, we will assume that we have $H\notin\{\pm G,\pm3G\}$, so in both cases we can use Lemma \ref{lemHyperGen} because our quadratic equations have non-zero coefficients. 

We now define addition laws on $V^Q_{1}$ and $V^Q_{-1}$ using Lemma \ref{lemHyperGen}. Let $\oplus^Q_{1}$ denote the addition law on $V^Q_{1}$ with neutral $(-H,G)$, $\oplus^Q_{-1}$ denote the addition law on $V^{Q}_{-1}$ with neutral $(-F,K)$, and write $\odot^Q_{1}$ and $\odot^{Q}_{-1}$ for the respective scalar products (as in Lemma \ref{lemHyperGen}).

We denote by $\sim_V$ the restriction of $\sim_V$ to $V_{\pm1}^Q$.

\begin{lemma}\label{lemHyperSpe}
Let $Q=(F,K,H,G)\in V$. The addition laws are compatible with the action of the multiplicative group, namely, for $(X_1,Y_1)$ and $(X_2,Y_2)$ points on $V^Q_{1}$ and $\alpha\ne0$, we have
\begin{equation}\label{eqaddcomp}
 (X_1,Y_1)\oplus^Q_{1} (X_2,Y_2) \sim_V  (\alpha X_1,\alpha Y_1)\oplus^{\nu^{-1}_{\alpha}(Q)}_1 (\alpha X_2,\alpha Y_2),
\end{equation}
and for $(X_1,Y_1)$ and $(X_2,Y_2)$ points on $V^{Q}_{-1}$ and $\alpha\ne0$, we have
\begin{equation}\label{eqaddcomp2}
 (X_1,Y_1)\oplus^{Q}_{-1} (X_2,Y_2) \sim_V 
 (\alpha X_1,\alpha Y_1)\oplus^{\nu_\alpha(Q)}_{-1} (\alpha X_2,\alpha Y_2). 
 \end{equation}
\end{lemma}
\begin{proof}
Given $F$ and $K$, we specialize Lemma \ref{lemHyperGen} to the curve $V^Q_{1}$, so we put $a=9K^2-F^2$, $b=9K^2-9F^2$ and $c=72$, and we obtain $(X_3,Y_3)=(X_1,Y_1)\oplus^Q_{1}(X_2,Y_2)$, where
$$
\begin{aligned}
X_3&=\frac{1}{c}\left( N_X(aX_1X_2+bY_1Y_2) - N_Y(bX_1Y_2+bX_2Y_1)\right)\\
&=\frac{1}{72}\left( -H((9K^2-F^2)X_1X_2+9(K^2-F^2)Y_1Y_2) - 9G(K^2-F^2)(X_1Y_2+X_2Y_1)\right),
\end{aligned}
$$
and
$$
\begin{aligned}
Y_3&=\frac{1}{c}\left(N_X(aX_1Y_2+aX_2Y_1)- N_Y(aX_1X_2+bY_1Y_2)\right)\\
&=\frac{1}{72}\left( -H(9K^2-F^2)(X_1Y_2+X_2Y_1) - G((9K^2-F^2)X_1X_2+9(K^2-F^2)Y_1Y_2)\right). 
\end{aligned}
$$
On the other hand, if we write $(X_3',Y_3')$ for the coordinates of the right-hand side of Equation \eqref{eqaddcomp}, and consider $\nu_\alpha^{-1}(Q)=(F/\alpha,K/\alpha,\alpha H,\alpha G)$ instead of $Q$, we see that $(X_3',Y_3')=(\alpha X_3,\alpha Y_3)$, and 
$$
(F,K,X_3,Y_3)\sim_V \left(\frac{F}{\alpha},\frac{K}{\alpha},\alpha X_3,\alpha Y_3\right). 
$$

Analogously, given $H$ and $G$ and specializing Lemma \ref{lemHyperGen} to the curve $V^Q_{-1}$, if $(X_3,Y_3)=(X_1,Y_1)\oplus^Q_{-1}(X_2,Y_2)$, we have
$$
X_3=\frac{1}{72}\left( -F((9G^2-H^2)X_1X_2+9(G^2-H^2)Y_1Y_2) - 9K(G^2-H^2)(X_1Y_2+X_2Y_1)\right),
$$
and
$$
Y_3=\frac{1}{72}\left( -F(9G^2-H^2)(X_1Y_2+X_2Y_1) - K((9G^2-H^2)X_1X_2+9(G^2-H^2)Y_1Y_2)\right). 
$$
In this case, if we write $(X_3',Y_3')$ for the coordinates of the right-hand side of Equation \eqref{eqaddcomp2}, and consider $\nu_\alpha(Q)=(\alpha F,\alpha K,H/\alpha,G/\alpha)$ instead of $Q$, we see that $(X_3',Y_3')=(\alpha X_3,\alpha Y_3)$, and 
$$
(X_3,Y_3,H,G)\sim_V \left(\alpha X_3,\alpha Y_3,\frac{H}{\alpha},\frac{G}{\alpha}\right). 
$$
\end{proof}

\begin{lemma}\label{lemIndHyp}
Let $Q=(F,K,H,G)\in V$, $Q_1=(H,G)$, and $Q_{-1}=(F,K)$. For any integer $n$ and $\varepsilon=\pm1$, we have 
\begin{equation}\label{EqMultInduc}
(n+2)\odot^Q_\varepsilon Q_\varepsilon=\phi^Q_{\varepsilon}\cdot \left((n+1)\odot^Q_{\varepsilon} Q_\varepsilon\right)-n\odot^Q_{\varepsilon} Q_\varepsilon,
\end{equation}
where  
$$
\phi^Q_{\varepsilon}=\frac{1}{36}\left(-(9\varepsilon K^2-F^2)H^2-(9K^2-9\varepsilon F^2)G^2\right),
$$
which simplifies to 
$$
\phi^Q_1=\frac{G^2(F^2-K^2)-4}{2}\qquad\textrm{and}\qquad \phi^Q_{-1}=\frac{K^2(H^2-G^2)-4}{2},
$$
and where the operations $\cdot$ and $-$ are the usual $\Fcal$-vector space operations on $\Fcal^2$. 
\end{lemma}
\begin{proof}
This is an immediate consequence of Lemma \ref{lemHyperGen}, from which we take the notation. 

Suppose $\varepsilon=1$, so $a=9K^2-F^2$, $b=9K^2-9F^2$, $c=72$, $R=Q_1=(H,G)$ and $N=(-H,G)$. The coefficient $\phi^Q_1$ of $u_{n+1}$ is then (eliminating $H^2$ using Equation \eqref{eqVFK}) 
 $$
 \begin{aligned}
\frac{2}{c}(aR_X N_X-bR_Y N_Y)&=
\frac{1}{36}(-(9K^2-F^2)H^2-(9K^2-9F^2)G^2)\\
 &=
\frac{1}{36}(-(9K^2-9F^2)G^2-72-(9K^2-9F^2)G^2). 
\end{aligned}
$$

For $\varepsilon=-1$, we apply Lemma \ref{lemHyperGen} with $a=9G^2-H^2$, $b=9G^2-9H^2$, $c=72$, $R=Q_{-1}=(F,K)$ and $N=(-F,K)$, so the coefficient $\phi^Q_{-1}$ of $u_{n+1}$ is 
 $$
\frac{1}{36}(-(9G^2-H^2)F^2-(9G^2-9H^2)K^2), 
$$
and we conclude the expression for $\phi^Q_{-1}$ by eliminating $F^2$ using Equation \eqref{eqVHG}.  
\end{proof}

Note that for $\Fcal=\Q$, if $F$ and $K$ are integers and have the same parity then $\phi^Q_1$ is an integer, and similarly, if $G$ and $H$ are integers and have the same parity then $\phi^Q_{-1}$ is an integer. 

We want now to transfer the induction in Lemma \ref{lemIndHyp} to the B\"uchi surface. Let $\sigma=(x_1,x_2,x_3,x_4)\in B_4$ (non-trivial, for Lemma \ref{lemSpeV}), and choose some $Q\in V$ such that $\psi(Q)=\sigma$. We put 
$$
n\star_\varepsilon\sigma:=\psi^Q_\varepsilon(n\odot^Q_\varepsilon Q_\varepsilon). 
$$

Observe that the definition of $\star_\varepsilon$ is independent of the choice of $Q$ thanks to Lemma \ref{lemHyperSpe}. Unless necessary, we may omit the letter $Q$ as an exponent in the notation.

We have
$$
\begin{aligned}
(n+2)\star_\varepsilon\sigma&=\psi_\varepsilon((n+2)\odot_\varepsilon Q_\varepsilon)\\
&=\psi_\varepsilon(\phi_\varepsilon\cdot ((n+1)\odot_\varepsilon Q_\varepsilon)-n\odot_\varepsilon Q_\varepsilon)\\
&=\phi_\varepsilon\cdot \psi_\varepsilon((n+1)\odot_\varepsilon Q_\varepsilon)-\psi_\varepsilon(n\odot_\varepsilon Q_\varepsilon)\\
&=\phi_\varepsilon\cdot ((n+1)\star_\varepsilon\sigma)-n\star_\varepsilon\sigma.
\end{aligned}
$$
thanks to Lemma \ref{lemIndHyp}, and the $\Fcal$-linearity of $\psi_\varepsilon$. Next, we need to express $\phi_\varepsilon$ in terms of $\sigma$. Using Lemma \ref{lemIndHyp} and the definition \eqref{eqpsi} of $\psi$ we have:  
$$
\begin{aligned}
\phi_\varepsilon&=\frac{1}{36}(-(9\varepsilon K^2-F^2)H^2-(9K^2-9\varepsilon F^2)G^2)\\
&=\frac{F^2H^2-9K^2G^2}{36}+9\varepsilon\frac{F^2G^2-K^2H^2}{36}\\
&=\frac{(FH-3KG)(FH+3KG)}{36}+\varepsilon \frac{(FG-KH)(FG+KH)}{4}\\
&=x_2x_3+\varepsilon x_1x_4.
\end{aligned}
$$
We put 
$$
\varphi_\varepsilon(\sigma)=x_2x_3+\varepsilon x_1x_4. 
$$ 
We then have
$$
(n+2)\star_\varepsilon\sigma=\varphi_\varepsilon(\sigma)\cdot ((n+1)\star_\varepsilon\sigma)-n\star_\varepsilon\sigma.
$$

Since this is a second order linear relation, we only need two initial values to determine it. We have $1\star_\varepsilon \sigma=\psi_\varepsilon(1\odot_\varepsilon Q_\varepsilon)=\psi_\varepsilon(Q_\varepsilon)=\sigma$, and we have 
$$
\begin{aligned}
0\star_1\psi_1 (Q_1)&=\psi_1(0\odot_{1} Q_1)=\psi_1(-H,G)=\psi(F,K,-H,G)\\
&=\left(\frac{FG-K(-H)}{2}, \frac{F(-H)-3KG}{6}, \frac{F(-H)+3KG}{6} ,  \frac{FG+(-H)K}{2}\right)\\
&=\left(\frac{FG+KH}{2}, -\frac{FH+3KG}{6}, -\frac{FH-3KG}{6} ,  \frac{FG-HK}{2}\right)\\
&=\tau\left(\frac{FG-KH}{2}, -\frac{FH-3KG}{6}, -\frac{FH+3KG}{6},  \frac{FG+HK}{2}\right)\\
&=\tau\mu_{23}\left(\frac{FG-KH}{2}, \frac{FH-3KG}{6}, \frac{FH+3KG}{6},  \frac{FG+HK}{2}\right)\\
&=\tau\mu_{23}\psi(F,K,H,G), 
\end{aligned}
$$
and
$$
\begin{aligned}
0\star_{-1}\psi_{-1} (Q_{-1})&=\psi_{-1}(0\odot_{-1} Q_{-1})=\psi_{-1}(-F,K)=\psi(-F,K,H,G)\\
&=\left(\frac{(-F)G-KH}{2}, \frac{(-F)H-3KG}{6}, \frac{(-F)H+3KG}{6} ,  \frac{(-F)G+HK}{2}\right)\\
&=\left(-\frac{FG+KH}{2}, -\frac{FH+3KG}{6}, -\frac{FH-3KG}{6} ,  -\frac{FG-HK}{2}\right)\\
&=\tau\left(-\frac{FG-KH}{2}, -\frac{FH-3KG}{6}, -\frac{FH+3KG}{6},  -\frac{FG+HK}{2}\right)\\
&=-\tau\left(\frac{FG-KH}{2}, \frac{FH-3KG}{6}, \frac{FH+3KG}{6},  \frac{FG+HK}{2}\right)\\
&=-\tau\psi(F,K,H,G). 
\end{aligned}
$$
Therefore, we have 
$$
0\star_1\sigma=\tau\mu_{23}\sigma \qquad \textrm{and} \qquad 0\star_{-1}\sigma=-\tau\sigma. 
$$

The duplication formula on $V_{1}$ and on $V_{-1}$ gives 
$$
2\star_1\sigma=(x_2x_3+x_1x_4)\sigma-\tau\mu_{23}\sigma
$$
and
$$
2\star_{-1}\sigma=(x_2x_3-x_1x_4) \sigma+\tau\sigma. 
$$
These are the endomorphisms $h_\varepsilon$ of $B_4$ from \cite{SaezVidauxVsemirnov2024}. More generally, $[\varepsilon;n-1]\sigma$ from \cite{SaezVidauxVsemirnov2024} correspond to what we denote here $n\star_\varepsilon\sigma$, because they satisfy the same second-order recurrence relation and have the same initial conditions.

\section{Acknowledgements and use of AI}

X.V. was supported by Research Project VRID2025001477INV from Universidad de Concepci\'on, Chile. 

The basic idea for this note was discovered in April 2022, while trying to find new endomorphisms on the surface $B_4$. The mathematical content is 100\% human, though various free AI models were used from time to time for bibliography and search for typos.

\bibliographystyle{alpha}
\bibliography{buchi}



%

\end{document}